\ifdefined\pdfoutput\pdfoutput=1\fi
\documentclass[preprint,11pt,a4paper,nonatbib]{elsarticle}
\usepackage[T1]{fontenc}
\usepackage{lmodern}
\usepackage{amsmath,amssymb,amsthm,booktabs}
\usepackage[hmargin=26mm,vmargin=26mm]{geometry}
\usepackage[expansion=false]{microtype}
\usepackage[hidelinks,bookmarksnumbered]{hyperref}
\hypersetup{pdftitle={Sharp bases for tensor identities of two-dimensional Hopf algebras},
 pdfauthor={Aifa Wang and Lili Wang},pdfsubject={Hopf algebras and tensor identities}}
\newtheorem{theorem}{Theorem}[section]
\newtheorem{lemma}[theorem]{Lemma}
\newtheorem{corollary}[theorem]{Corollary}
\newtheorem{proposition}[theorem]{Proposition}
\theoremstyle{definition}
\newtheorem{example}[theorem]{Example}
\newtheorem{remark}[theorem]{Remark}
\newtheorem{question}[theorem]{Question}
\numberwithin{equation}{section}
\newcommand{\id}{\mathrm{id}}
\newcommand{\eps}{\varepsilon}
\newcommand{\F}{\mathbb F}
\newcommand{\Hp}{H_{\mathrm p}}
\newcommand{\Hg}{H_{\mathrm g}}
\newcommand{\Hf}{H_{\mathrm f}}
\newcommand{\Hs}{H_{\ast}}
\newcommand{\op}{\otimes}
\newcommand{\tp}[1]{^{\otimes #1}}
\newcommand{\Lin}{\mathcal L}
\newcommand{\Poly}{\mathcal P}
\newcommand{\charac}{\operatorname{char}}
\newcommand{\Ker}{\operatorname{ker}}
\newcommand{\unit}{\mathbf{1}}
\newcommand{\HH}{\mathsf H}
\newcommand{\nn}{\mathbb Z_{\ge 0}}
\newcommand{\sset}[1]{\{1,\dots,#1\}}
\begin{document}
\begin{frontmatter}
\title{Sharp bases for tensor identities of two-dimensional Hopf algebras}
\author{Aifa Wang}
\ead{wangaf@cqut.edu.cn}
\author{Lili Wang}
\ead{wllaf@cqut.edu.cn}
\address{School of Mathematical Sciences, Chongqing University of Technology,
Chongqing 400054, P.R. China}

\begin{abstract}
For every two-dimensional Hopf algebra over a field we determine
the minimal triples of variable count, output arity and total
degree for bases of polynomial tensor identities. We consider both
formal deduction and implication among all Hopf algebras over the
same field. Each minimal triple is attained by a single identity.

Let \(k\) be a field of even order \(q\). When \(x\) is primitive
in \(k[x]/(x^2)\), every formal basis contains an identity with at
least two variables, at least \(q+1\) outputs and degree at least
\(q+1\). The least triple under semantic implication is \((1,2,2)\).
Thus the gaps in output arity and degree are both \(q-1\), unbounded
even in dimension two. When \(1+x\) is group-like, the sharp output
and degree bounds are \(q\) for both notions of basis. For each
coproduct we give a criterion for a family to complete the linear
identities and the scalar law \(z^q=z\) to a formal basis. The
criterion tests projections onto a single output arity.
\end{abstract}

\end{frontmatter}
\thispagestyle{plain}
\raggedbottom

\section{Introduction}
Let \(k=\F_q\) have characteristic two. Up to isomorphism the dual
numbers \(k[x]/(x^2)\) admit two Hopf structures, with coproducts
\[
 \Delta_0 x=x\op1+1\op x,\qquad
 \Delta_1 x=x\op1+1\op x+x\op x.
\]
In the first, \(x\) is primitive. In the second, \(1+x\) is group-like.
Both have \(\eps(x)=0\). Put \(P(X)=v_X=X-\eps(X)1\).
The identity
\begin{equation}\label{eq:opening}
 v_X\tp{q}\op v_Y=v_X\op v_Y\tp{q}
\end{equation}
holds in both algebras. Indeed, for \(v_X=t x\) and \(v_Y=z x\)
it reduces to \(t^qz=tz^q\).

The coproduct determines how many outputs are needed to derive
\eqref{eq:opening}. With \(\Delta_0\), even all identities with at
most \(q\) outputs taken together do not suffice under the rules of
Section~\ref{sec:rules}. With \(\Delta_1\), let \(\delta_q\) be the
iterated coproduct followed by \(P\) on each of its \(q\) outputs.
Since \(1+x\) is group-like, \(\delta_q(x)=x\tp{q}\). Hence
\(t^q=t\) gives
\[
                  v_X\tp{q}=\delta_q(v_X).
\]
Using this relation on both sides of \eqref{eq:opening} leaves
\(\delta_q(v_X)\op v_Y=v_X\op\delta_q(v_Y)\). The two linear maps
send \(x\op x\) to \(x\tp{q+1}\) and kill the other basis tensors.
Although this last relation has \(q+1\) outputs, it follows from
\(v_Xv_Y=0\), which has just one output
(Theorem~\ref{thm:linear}).

We consider maps between tensor powers obtained from the five Hopf
structure maps and permutations by composition, tensor product and
\(k\)-linear combination. A linear identity is an equality of such
maps. A polynomial identity allows repeated arguments, as in
\(X\op\Delta X\). A basis generates all identities of the given
kind relative to the Hopf axioms and the rules in
Section~\ref{sec:rules}. The size of intermediate tensor powers is
unrestricted.

Our linear identities are the multilinear Hopf identities of
Gordienko~\cite[Section~5.4, Theorem~5.9]{Gordienko}. For \(kC_2\)
in characteristic different from two, he gave generators and
computed the codimensions.
We give an equivalent presentation by a single relation of type
\((2,2)\) and prove that neither arity can be decreased.
Allowing repeated arguments leads to a different question over a
finite field, as \eqref{eq:opening} illustrates.

\subsection{Main results}
We measure a linear identity by its input and output arities
\((r,s)\), and a polynomial identity by the triple \((n,s,d)\)
of variable count, output arity and total degree. For a set of
identities we take the supremum in each coordinate.

Now let \(k\) be any field. In characteristic two write
\(\Hp,\Hg\) for the two algebras with coproducts \(\Delta_0,\Delta_1\),
respectively, and \(\Hf=k^{C_2}\). We have \(\Hg\cong kC_2\).
In other characteristics put \(\Hs=kC_2\cong k^{C_2}\).
These exhaust the two-dimensional Hopf algebras up to isomorphism
(Lemma~\ref{lem:classification}).

\begin{theorem}\label{thm:main}
Let \(H\) be a two-dimensional Hopf algebra over \(k\). With respect
to the deduction rules of Section~\ref{sec:rules}, the following are
the coordinatewise minima over all bases, finite or infinite.
For each entry one identity attains all the minima simultaneously.
\[
\begin{array}{@{}lccc@{}}
\toprule
 & \text{Linear} &\multicolumn{2}{c}{\text{Polynomial}}\\
\cmidrule(l){3-4}
 H &(r,s)&(n,s,d),\ |k|=q &(n,s,d),\ |k|=\infty\\
\midrule
 \Hp &(2,2)&(2,q+1,q+1)&(2,2,2)\\
 \Hg &(2,1)&(2,q,q)&(2,1,2)\\
 \Hf &(1,2)&(1,2,q)&(1,2,1)\\
 \Hs &(2,2)&(1,2,q)&(1,2,2)\\
\bottomrule
\end{array}
\]
\end{theorem}

The minima in Theorem~\ref{thm:main} concern the size of a basis
as a whole. For \(\Hp\) over \(\F_q\) we prove more. Every formal
polynomial basis contains a \emph{single member} with at least two
variables, at least \(q+1\) outputs and degree at least \(q+1\)
(Proposition~\ref{prop:finitelower}). For \(\Hg\) the output and
degree bounds must occur together, but the variable bound can occur
separately. Indeed, \(v_Xv_Y=0\) has two variables and one output,
while \(v_X\tp{q}=\delta_q(v_X)\) has one variable and \(q\) outputs.
Together with \(\eps(X)^q=\eps(X)\) these form a basis.

How much do the bounds depend on the rules of deduction? A set of
identities of \(H\) is a \emph{semantic basis} if every Hopf algebra
over \(k\) satisfying the set satisfies all the identities of \(H\).
The test algebras may have arbitrary dimension.

\begin{corollary}\label{cor:unbounded}
Let \(k=\F_q\) have characteristic two. For \(\Hp\) the least output
arity and the least total degree of a formal polynomial basis each
exceed the corresponding semantic minimum by \(q-1\). For \(\Hg\)
both differences are zero. Consequently, neither formal minimum
nor its excess over the semantic minimum can be bounded in terms
of dimension alone, even for commutative and cocommutative Hopf
algebras.
\end{corollary}
\begin{proof}
For \(\Hp\), Proposition~\ref{prop:semprimitive} gives the optimal
semantic basis
\[
           v_X^2\op1+(P\op P)\Delta(v_X)=0 .
\]
Its triple is \((1,2,2)\), whereas the formal minimum is
\((2,q+1,q+1)\). For \(\Hg\), Theorems~\ref{thm:main}
and~\ref{thm:semantic} give \((2,q,q)\) and \((1,q,q)\),
respectively. Now let \(q\) run through the powers of two.
\end{proof}

Over an infinite field of characteristic two, \(\Hg\) has a
one-variable semantic basis and a one-output semantic basis, but
no basis with both properties. The two minimal semantic triples
are \((1,2,2)\) and \((2,1,2)\) (Theorem~\ref{thm:semantic}).

\subsection{How to recognize a basis}
The splitting \(H=k1\oplus\Ker\eps\) gives a normal form in terms
of matrix units. Repeating arguments yields monomials in the
coordinates \(z_i,t_i\) of \(X_i=z_i1+t_i x\). For \(\Hp\), each
output component is homogeneous in the \(t_i\).
In particular, subtracting the two sides of \eqref{eq:opening} at
\(X_i,X_j\) gives
\[
    (t_i^q t_j-t_i t_j^q)\,x\tp{q+1}.
\]
For \(n\ge2\), Mercier and Rolland~\cite[Theorem~2.1]{MercierRolland}
proved that the binomials \(t_i^q t_j-t_i t_j^q\), \(1\le i<j\le n\),
generate the homogeneous vanishing ideal of \(\mathbb P^{n-1}(\F_q)\).
Beelen, Datta and Ghorpade~\cite[Theorems~2.5 and~2.8]{BeelenDattaGhorpade}
give the statement and prove that the generators form a universal
Gr\"obner basis. The exponent transfers in the proof of
Theorem~\ref{thm:poly} give a direct proof of generation.

The degree of a generator of this ideal does not by itself bound
the output arity of a tensor basis. Substitution can raise the degree,
and a composition can change the number of outputs. In
Section~\ref{sec:lower} we allow the augmentation coordinates to
range over a polynomial ring while keeping the counit values in \(k\).
For \(\Hp\) the one-variable identities, the identities with at
most \(q\) outputs and those of degree at most \(q\) all hold on
the same enlarged domain. Their formal consequences still hold
there, whereas \eqref{eq:opening} fails.

For \(\Hp\) and \(\Hg\), suppose we are given the linear identities
and the scalar law \(\eps(X)^q=\eps(X)\). Which additional identities
suffice? Put \(r=q+1\) for \(\Hp\) and \(r=q\) for \(\Hg\).
Modulo the given laws, the relations in \(n\) variables with \(r\)
outputs form a free module over the algebra of functions of the
counit coordinates. Its rank is \(\binom n2\) for \(\Hp\) and \(n\)
for \(\Hg\) (Proposition~\ref{prop:firstrelations}).

Theorem~\ref{thm:criterion} reduces the question for an arbitrary
family to this one output arity. The family completes the given
laws to a formal basis if and only if some member has a nonzero
class in this module after applying \(P\) to \(r\) outputs and
the counit to the rest. The families that fail this test all lie
in a single largest proper family closed under deduction and
containing the given laws. Corollary~\ref{cor:criticalquotient}
computes the corresponding quotient in every arity.

\subsection{Related work}
Gordienko and Morozova~\cite[Theorem~4.3]{GM} determine the
multilinear Hopf identities and codimensions of the Sweedler algebra
in characteristic different from two. Two other notions of identity
are relevant here. Kochetov~\cite{Kochetov} studies coidentities by
means of the dual algebra. Huber and Procesi~\cite{HuberProcesi}
study tensor polynomials on matrices with values in tensor powers.
Our expressions use all five Hopf operations and allow a variable
to occur in several input slots of a diagram.

Wadsley and Woods~\cite[Corollary~9]{WadsleyWoods} identify the PROP
for bicommutative Hopf monoids with the PROP of integer matrices.
On a fixed Hopf algebra distinct matrices can act by linearly
dependent maps. Section~\ref{sec:linear} describes the resulting
kernel in dimension two. Section~\ref{sec:ordinary} compares the
answers with those for the underlying associative algebras.

In a companion manuscript~\cite{WangWang} we study commutative or
cocommutative Hopf algebras of odd prime dimension \(p\). For the
primitive truncated polynomial algebra over a finite field of
characteristic \(p\), the first relation at the sharp bounds
involves the coefficients of \(x^{p-2}\) and \(x^{p-1}\), which
can belong to the same variable. In dimension two only \(x\)
has positive degree in the basis \(1,x\). The relation
\eqref{eq:opening} requires two distinct variables, and the critical
module has one generator for each unordered pair. All proofs here
are independent of the companion manuscript. Section~\ref{sec:questions}
asks how the bounds and the criterion extend beyond these examples.

\section{Tensor identities}\label{sec:rules}

\subsection{Linear expressions}
Let \(\HH\) be a formal Hopf object and \(\unit=\HH\tp{0}\) the
tensor unit. A linear expression of type \((r,s)\) is a map
\(\HH\tp{r}\to\HH\tp{s}\) built from
\[
 m\colon\HH\tp{2}\to\HH,\qquad \eta\colon\unit\to\HH,\qquad
 \Delta\colon\HH\to\HH\tp{2},\qquad
 \eps\colon\HH\to\unit,\qquad S\colon\HH\to\HH
\]
together with identities and permutations. We allow composition
(written from right to left), tensor product and \(k\)-linear
combinations of parallel maps. We suppress the associativity and unit
isomorphisms of the symmetric monoidal category. The defining relations
say that \((m,\eta)\) is an algebra, \((\Delta,\eps)\) is a coalgebra,
\(\Delta,\eps\) are unital algebra maps, and
\[
 m(S\op\id)\Delta=\eta\eps=m(\id\op S)\Delta.
\]
This is the \(k\)-linear PROP of Hopf algebras. For the terminology
of PROPs see Lack~\cite{Lack}. In formulas with arguments, \(1\)
denotes the unit supplied by \(\eta\).

Evaluation at \(H\) sends \(\HH\) to \(H\) and \(\unit\) to \(k\).
Write \(\Lin_H(r,s)\) for its image in type \((r,s)\). Writing an
identity as the vanishing of a difference identifies the linear
identities of \(H\) with the kernel of evaluation. A basis generates
this kernel as a tensor ideal. Thus one may take linear combinations,
compose on either side and tensor on either side with arbitrary maps.

\subsection{Polynomial expressions}
Adjoin symbols \(X_i\colon\unit\to\HH\). A map
\(\unit\to\HH\tp{s}\) involving \(X_1,\ldots,X_n\) now defines a
function \(H^n\to H\tp{s}\). There are no named elements of \(H\)
apart from scalar multiples of \(1\), and no traces, duality maps
or actions on auxiliary algebras.

A monomial is a diagram before taking linear combinations. Its degree
counts occurrences of the symbols \(X_i\), with multiplicity. Let
\(F_{\le d}(n,s)\) be the span of monomials of degree at most \(d\)
in the \(k\)-linear Hopf PROP with the variables adjoined. At this
stage we impose only the universal Hopf and symmetric monoidal
relations. The total degree of an identity \(f=g\) is the least
\(d\ge0\) for which \(f-g\in F_{\le d}(n,s)\). In particular, the
degree is measured before imposing any identity specific to \(H\).
The output arity is the tensor exponent of the final target.

Besides the Hopf axioms and bilinearity of composition and tensor
product, the rules of deduction are as follows.
\begin{enumerate}
\item An expression may be replaced by an equal one in any context.
A variable may be replaced uniformly by any expression
\(\unit\to\HH\). This expression may contain parameters but has
no open inputs.
\item If each of \(Z_1,\ldots,Z_j\) occurs exactly once in every
monomial of an identity, leave these input slots open, in this order,
using permutations. The result is an identity of maps on
\(\HH\tp{j}\) with all other variables as parameters. Conversely, a
map identity can be evaluated on any expression with \(j\) outputs.
\end{enumerate}
The second rule, called \emph{opening inputs}, is valid because
decomposable tensors span a tensor power. It requires formal
multilinearity. For example, it cannot be applied to the two copies
of \(X\) in \(X\op X\). In measuring a relation with open inputs we
evaluate each on a fresh variable of degree one. The rules do not
authorize extraction of coefficients from an equality of polynomial
functions or cancellation of a tensor factor known to be nonzero in
\(H\).

Write \(\Sigma\vdash f=0\) for derivability by these rules.
A \emph{formal basis} of the polynomial identities of \(H\) is a set
\(\Sigma\) of identities of \(H\) such that \(\Sigma\vdash f=0\)
for every polynomial identity \(f=0\) of \(H\). In particular it
must yield the linear identities specific to \(H\). We use
\emph{basis} in this sense unless specified otherwise.

For comparison, write \(\Sigma\models_k f=0\) if every Hopf algebra
over \(k\) satisfying \(\Sigma\) also satisfies \(f=0\). The dimension
of a test algebra is unrestricted, and its tensor powers are taken
over \(k\). A \emph{semantic basis} of \(H\) is a set of identities
of \(H\) implying all its identities of the given kind in this sense.
Every formal deduction is valid in each such algebra. The converse
can fail, as we shall see in Section~\ref{sec:semantic}.

\subsection{Hopf algebras of dimension two}
A unital algebra of dimension two is generated by any nonscalar
element, hence is commutative. Its Hopf structures therefore correspond
to finite group schemes of order two. For the classification of
group schemes of prime order see Tate and Oort~\cite{TateOort}.
In dimension two we can compute the structure constants directly.

\begin{lemma}\label{lem:classification}
For any two-dimensional \(H\), take \(0\ne x\in\Ker\eps\). In the
basis \(1,x\) there are \(a,b\in k\) such that
\begin{equation}\label{eq:params}
 x^2=ax,\qquad
 \Delta x=x\op1+1\op x+b\,x\op x,\qquad
 ab=-2,\qquad S=\id .
\end{equation}
Up to isomorphism the possibilities for \((a,b)\) are
\[
 \Hp:(0,0),\quad \Hg:(0,1),\quad \Hf:(1,0)
 \quad(\charac k=2),\qquad
 \Hs:(1,-2)\quad(\charac k\ne2).
\]
\end{lemma}
\begin{proof}
Since \(\eps(1)=1\), the augmentation ideal \(\Ker\eps\)
has dimension one and \(1,x\) form a basis. The multiplicativity
of \(\eps\) gives \(x^2=ax\). Applying \(\eps\) to either factor
of \(\Delta x\) determines every coefficient except
that of \(x\op x\). Comparing the coefficients of
\(x\op x\) in \((\Delta x)^2=a\Delta x\) gives
\[
 2+4ab+a^2b^2=ab,\qquad (ab+1)(ab+2)=0 .
\]
Evaluating \(m(S\op\id)\Delta=\eta\eps\) at \(1\) gives \(S(1)=1\).
Composing with \(\eps\) gives
\((\eps S\op\eps)\Delta=\eps\), hence \(\eps S=\eps\).
Write \(Sx=cx\). At \(x\) the antipode equation becomes
\((c+1+abc)x=0\), so \(c(1+ab)=-1\). This excludes \(ab=-1\)
and gives \(ab=-2,\ c=1\). Replacing \(x\) by \(\lambda x\),
with \(\lambda\in k^\times\), replaces the pair by
\((\lambda a,b/\lambda)\). If \(a\ne0\) we can take \(\lambda=a^{-1}\).
If \(a=0\), then \(2=0\) and we can normalize any nonzero \(b\) to
\(1\). Every isomorphism preserves \(\Ker\eps\), so the resulting
pairs are inequivalent.

For existence, write \(C_2=\{1,g\}\). In the group algebra take
\(x=g-1\) in characteristic two and \(x=(1-g)/2\) otherwise.
In the function algebra take \(x\) to be the characteristic function
of \(\{g\}\), with \((\Delta f)(u,v)=f(uv)\). These choices realize
the three nonzero pairs. For the remaining pair use \(k[x]/(x^2)\)
with \(x\) primitive. In characteristic two
\((x\op1+1\op x)^2=0\), and the coalgebra and antipode axioms
follow by evaluating them at \(1,x\).
\end{proof}

\section{The linear kernel}\label{sec:linear}

Put
\[
 u=\eta\eps,\qquad P=\id-u,\qquad I_j=P\tp{j},\qquad
 \mu=m I_2,\qquad \delta=I_2\Delta,\qquad F=(\tau-\id)I_2,
\]
where \(I_0=\id_{\unit}\) and \(\tau\) interchanges two factors.
The maps \(u,P\) are complementary idempotents. We have
\(P\mu=\mu,\ \delta P=\delta\), as follows from
\(\eps m=\eps\op\eps\) and \(\Delta\eta=\eta\op\eta\).
We call a factor on which \(P\) acts a projected factor. On the
algebras in Lemma~\ref{lem:classification} we have
\[
 \mu(x\op x)=ax,\qquad \delta x=b\,x\op x .
\]

For \(B\subseteq\sset{s}\) let \(E_B\in H\tp{s}\) have \(x\)
in the positions of \(B\) and \(1\) elsewhere. For
\(A\subseteq\sset{r}\) let \(M_{B,A}\) send \(E_A\) to \(E_B\)
and all other basis tensors to zero.

\begin{theorem}\label{thm:linear}
For each \(H\) the relations in its row generate the kernel of
evaluation as a tensor ideal. A basis of \(\Lin_H(r,s)\) consists of
\(M_{\varnothing,\varnothing}\) and the matrix units \(M_{B,A}\)
with \((|A|,|B|)\) among the positive pairs in that row.
\begin{equation}\label{eq:linearbasis}
\begin{array}{@{}lll@{}}
\toprule
 H&\text{Relations}&\text{Allowed pairs }(i,j)\\
\midrule
 \Hp & \mu=0,\ \delta=0 &i=j\\
 \Hg & \mu=0 &i\le j\\
 \Hf & \delta=0 &i\ge j\\
 \Hs & S=\id,\ F=0 &\text{all }i,j>0\\
\bottomrule
\end{array}
\end{equation}
In characteristic two the pair \(S=\id,\ F=0\) is a basis for
the common linear identities of \(\Hp,\Hg,\Hf\).
\end{theorem}

\begin{proof}
The relations hold by \eqref{eq:params}. In each case they imply
\begin{equation}\label{eq:local}
 S=\id,\qquad F=0,\qquad
 \mu\delta=-2P,\qquad \delta\mu=-2 I_2 .
\end{equation}

\smallskip
\noindent\emph{The antipode and the symmetry.}
Expanding \((P+u)\tp{2}\Delta\) and applying the counit laws gives
\begin{equation}\label{eq:expand}
 \Delta=\delta+P\op\eta+\eta\op P+(\eta\op\eta)\eps,\qquad
 m\Delta=\mu\delta+2P+u .
\end{equation}
If \(S=\id\), the antipode law yields \(\mu\delta=-2P\).
If \(2=0\) and either \(\mu\) or \(\delta\) is zero, then
\(m\Delta=u\). In the convolution product \(f*g=m(f\op g)\Delta\)
the unit is \(u\). Hence
\[
 S=S*u=S*(\id*\id)=(S*\id)*\id=\id .
\]
For projected inputs \(v,w\), write
\(\delta v=\sum v'\op v''\) and similarly for \(w\), using Sweedler
notation~\cite{Sweedler} for the reduced coproduct. Applying \(I_2\)
to the bialgebra
compatibility relation \(\Delta(vw)=\Delta(v)\Delta(w)\) gives
\begin{equation}\label{eq:cross}
\begin{aligned}
 \delta\mu(v\op w)={}&v\op w+w\op v\\
 &+\sum(vw'\op w''+w'\op vw'')\\
 &+\sum(v'w\op v''+v'\op v''w)\\
 &+\sum v'w'\op v''w'' .
\end{aligned}
\end{equation}
These sums abbreviate composites of maps on input slots. If
\(\mu=0\) or \(\delta=0\), the left side and all but the first line
on the right vanish. Thus \(v\op w+w\op v=0\), which gives \(F=0\)
in characteristic two.

\smallskip
\noindent\emph{Two successive operations.}
Since \(F=0\), each adjacent transposition fixes \(I_j\), hence
so does every permutation of the \(j\) factors. Naturality gives
\[
 \mu\op P=P\op\mu,\qquad \delta\op P=P\op\delta .
\]
For example, one moves the last input of \(\mu\op P\) to the first
position and interchanges the two outputs. Both permutations disappear
after projection. Set \(T=\mu\delta\). Each of the four terms with
one product in \eqref{eq:cross} is \(T\op P\), since the first of
them is
\[
 (\mu\op P)(P\op\delta)
   =(\mu\op P)(\delta\op P)=T\op P
\]
and all other placements are equivalent. The last term is
\((\mu\op\mu)(\delta\op\delta)=T\op T\). Thus
\[
 \delta\mu=2I_2+4(T\op P)+T\op T
          =(2-8+4)I_2=-2 I_2 .
\]

\smallskip
\noindent\emph{Normal form.}
For \(B\subseteq\sset{s}\) define
\[
 p_B=\bigotimes_{\ell=1}^s p_{B,\ell},\qquad
 p_{B,\ell}=\begin{cases}P&\ell\in B,\\u&\ell\notin B.\end{cases}
\]
Work in the quotient \(\mathcal C\) of the \(k\)-linear Hopf PROP by
the tensor ideal generated by the relations in the chosen row of
\eqref{eq:linearbasis}. The \(p_B\) are mutually orthogonal
idempotents with sum \(\id\). Using the same notation on the input
side, decompose each map \(f\) of type \((r,s)\) as the sum of its
components \(p_B f p_A\). Fix \(A,B\) and put \(i=|A|\), \(j=|B|\).

Insert \(\id=u+P\) on each internal factor and expand. Mismatched
projections give zero. At a multiplication the unit laws remove the
inserted units. At a comultiplication use \eqref{eq:expand}. The
antipode disappears by \eqref{eq:local}. On the projected factors
only \(\mu,\delta\) and identities remain. None can create the first
projected factor or remove the last one. If exactly one of \(i,j\)
is zero, the component vanishes. For \(i=j=0\) it is a multiple of
\(\eta\tp{s}\eps\tp{r}\).

For \(i,j>0\), the interchange law lets us apply the operations
one at a time. At a given number of factors all positions for an
operation are equivalent. If a split is immediately followed by a
product, multiply the two outputs of that split. For a product followed
by a split, split that product. Either step removes two operations
and gives the scalar \(-2\) by \eqref{eq:local}. Repetition leaves
a sequence of products alone or of splits alone, or no operation.
Thus, up to a scalar, the component applies \(\eps\) off \(A\),
acts on the \(i\) projected inputs by \(i-j\) products if \(i>j\),
by \(j-i\) coproducts if \(i<j\), and by \(I_i\) if \(i=j\), then
places the results in \(B\) and inserts units elsewhere. The zero
relations in \eqref{eq:linearbasis} exclude precisely the pairs
omitted from the table. Thus each space
\(p_B\mathcal C(r,s)p_A\) has dimension at most one.

\smallskip
\noindent\emph{Independence.}
For a positive allowed pair the map just described evaluates to
\(c_{i,j}M_{B,A}\), where
\begin{equation}\label{eq:scalar}
 c_{i,j}=
 \begin{cases}
  a^{i-j}&i>j,\\
  1&i=j,\\
  b^{j-i}&i<j .
 \end{cases}
\end{equation}
In every allowed case \(c_{i,j}\ne0\), and
\(\eta\tp{s}\eps\tp{r}\) evaluates to \(M_{\varnothing,\varnothing}\).
The matrix units are independent. Evaluation on the quotient is
therefore injective in every type, proving the assertion about the
kernel.

For the common theory in characteristic two, use only \(S=\id,F=0\).
The same reduction permits all positive pairs. Each pair survives in
at least one of \(\Hg,\Hf\). A relation that vanishes in both must
therefore have zero coefficient at each pair.
\end{proof}

\begin{corollary}\label{cor:dimension}
For all \(r,s\ge0\),
\[
 \dim_k\Lin_H(r,s)=
  1+\sum_{\substack{1\le i\le r,\ 1\le j\le s\\(i,j)\text{ allowed}}}
  \binom ri\binom sj .
\]
In particular, in type \((2,2)\) the four dimensions in the order
of \eqref{eq:linearbasis} are \(6,8,8,10\).
\end{corollary}

For \(\Hs\) the formula reads
\[
       1+(2^r-1)(2^s-1)=2^{r+s}-2^r-2^s+2.
\]
This is the codimension computed in
\cite[Theorem~5.9]{Gordienko}. We record the change of generators
explicitly. In our notation the four identities of
\cite[Eq.~(5.3)]{Gordienko} are
\begin{equation}\label{eq:Gordienko}
 \tau\Delta=\Delta,\qquad m\tau=m,\qquad m\Delta=u,\qquad
 \delta\op P=P\op\delta .
\end{equation}
The third identity makes \(\id\) its own convolution inverse, so
\(S=\id\) and \(\mu\delta=-2P\) by \eqref{eq:expand}. For projected
inputs \(v,w\) put \(K(v,w)=\delta(v)\op w=v\op\delta(w)\).
The two expressions and cocommutativity show that \(K(v,w)\) is fixed
by each adjacent transposition. Reversing the three factors gives
\(w\op\delta(v)=K(w,v)\). Applying \(\mu\op P\) to
\(K(v,w)=K(w,v)\) gives
\[
              -2v\op w=-2w\op v .
\]
Since \(2\) is invertible, this is \(F=0\). Conversely, \(F=0\)
gives \(\mu\tau=\mu\) and \(\tau\delta=\delta\). Expanding
\(m=m((P+u)\op(P+u))\) and using \eqref{eq:expand} gives
commutativity and cocommutativity. The antipode law with \(S=\id\)
gives \(m\Delta=u\), and the permutation argument in the proof of
Theorem~\ref{thm:linear} gives the last identity in
\eqref{eq:Gordienko}. Proposition~\ref{prop:linearoptimal} below
reduces the largest output arity from three to two and proves
optimality.

Consider the matrix description of Wadsley and
Woods~\cite[Corollary~9]{WadsleyWoods}. For \(kC_2\) the action
factors through reduction modulo two. To see this, label the group
basis tensors of
\((kC_2)\tp{r}\) by the elements of \(\F_2^r\).
Multiplication adds labels, comultiplication copies them and the
antipode fixes them. Thus each diagram acts on labels by a binary
matrix, and conversely each such matrix occurs by copying the inputs
and adding the selected labels in each row. In type \((2,2)\) the
sixteen matrices give sixteen operators. By
Corollary~\ref{cor:dimension} their span has dimension eight in
characteristic two and ten otherwise.

\subsection{Minimal input and output arities}
\begin{proposition}\label{prop:linearoptimal}
The least pairs \((r,s)\) for \(\Hp,\Hg,\Hf,\Hs\) are
\((2,2),(2,1),(1,2),(2,2)\), respectively. The common linear
identities in characteristic two have least pair \((2,2)\).
In every case one relation suffices.
\end{proposition}
\begin{proof}
For \(\Hg,\Hf\) the displayed relations in
\eqref{eq:linearbasis} have the required types. For \(\Hp\) and
\(\Hs\), respectively, use
\begin{equation}\label{eq:linearone}
 \mu\op\eta+\delta(P\op\eps)=0,\qquad
 (S-\id)\op u+F=0 .
\end{equation}
In the first relation, apply the counit to the second output to recover
\(\mu=0\), and put the unit in the second input to recover
\(\delta=0\). In the second relation, putting the unit in the second
input and applying the counit to the second output gives \(S=\id\).
Subtraction gives \(F=0\). This also works for the common theory.

No relation without inputs or without outputs can distinguish two
Hopf algebras. Moving units forward through a diagram without inputs
leaves a tensor of units. Moving counits backward in a diagram without
outputs leaves a tensor of counits. In either case the scalar in a
linear combination is independent of the algebra.

In the common normal form for \(\Hp\) and \(\Hf\), a single input
leaves only the empty pair and \(i=j=1\), with the same coefficients
in both algebras. Thus \(\Hf\) satisfies every one-input identity
of \(\Hp\), yet fails \(\mu=0\). Dually, \(\Hg\) satisfies every
one-output identity of \(\Hp\), yet fails \(\delta=0\).

Let \(G=C_2\times C_2\). Every identity with one input valid in
\(kC_2\) holds in \(kG\). For each \(g\in G\), send the generator of
\(C_2\) to \(g\). The resulting Hopf map carries the identity to one
on the input \(g\), and these inputs span \(kG\). In the other direction,
every identity with one output valid in \(k^{C_2}\) holds in \(k^G\).
Indeed the restrictions to the subgroups of order two are Hopf maps
and jointly separate functions. Both \(kG\) and \(k^G\) fail \(F=0\)
because their augmentation ideals contain two linearly independent
vectors. This proves the two-input bound for \(\Hg,\Hs\) and the two-output
bound for \(\Hf,\Hs\). Both arguments apply to the common identities
in characteristic two, which include \(F=0\).
\end{proof}

\section{Polynomial identities}\label{sec:polynomial}

For a variable \(X\) put \(e_X=\eps(X)\), \(v_X=P(X)\).
Write \(\delta_1=P\) and
\(\delta_{j+1}=(\delta\op I_{j-1})\delta_j\), with \(I_0=\id_\unit\).
The tensor power \(v_X\tp{q}\) has \(q\) outputs, while
the algebra power \(v_X^q\) has one.

\begin{theorem}\label{thm:poly}
Over an infinite field the linear relations in
\eqref{eq:linearbasis} form a polynomial basis. Over \(k=\F_q\) a
polynomial basis consists of those relations, \(e_X^q=e_X\) and
the following identity for \(H\).
\begin{equation}\label{eq:field}
\begin{array}{@{}ll@{}}
\toprule
 H&\text{Additional relation on projected inputs}\\
\midrule
 \Hp &v_X\tp{q}\op v_Y=v_X\op v_Y\tp{q}\\
 \Hg &v_X\tp{q}=\delta_q(v_X)\\
 \Hf,\Hs & v_X^q=v_X\\
\bottomrule
\end{array}
\end{equation}
\end{theorem}

\begin{proof}
Write \(X_i=z_i1+t_i x\), with \(z_i,t_i\) ranging independently
over \(k\). On \(\Hg\) we have
\(\delta_q x=x\tp{q}\), and on \(\Hf,\Hs\) we have \(x^2=x\).
Thus the displayed relations follow on evaluation from \(t^q=t\)
for \(t\in\F_q\).

For a positive allowed pair \((i,j)\), divide the projected map in
the normal form by the scalar \(c_{i,j}\) of \eqref{eq:scalar}.
Denote this normalized map by \(C_{i,j}\), so that
\(C_{i,j}(x\tp{i})=x\tp{j}\). Set \(C_{0,0}=\id_\unit\).
Give each occurrence of a variable in a monomial a separate input
slot. Apply Theorem~\ref{thm:linear} to the resulting map, then
evaluate all slots belonging to the same variable at that variable.
For a fixed set \(B\) of projected output positions, \(j=|B|\), each
term is now a scalar multiple of
\begin{equation}\label{eq:normalmono}
 \left(\prod_{\ell=1}^n e_{X_\ell}^{\alpha_\ell}\right)
 C_{i,j}\left(\bigotimes_{\ell=1}^n
          v_{X_\ell}\tp{\beta_\ell}\right),
 \qquad i=|\beta|=\sum_{\ell=1}^n\beta_\ell .
\end{equation}
Here \(\alpha,\beta\in\nn^n\). We suppress factors with exponent
zero and units outside \(B\). For \(j=0\) we have \(\beta=0\) and
use the empty tensor. Permutations of projected factors act trivially,
so we may order them as in \eqref{eq:normalmono}. Restoring the units
gives \(z^\alpha t^\beta E_B\) on evaluation. Over an infinite field
the monomials are linearly independent as functions. Hence any
identity reduces to zero by the linear relations alone.

Over \(\F_q\) let
\[
 \rho(0)=0,\qquad
 \rho(d)=1+((d-1)\bmod(q-1))\quad(d>0).
\]
Apply \(\rho\) componentwise to exponent vectors. A monomial and
its reduction have the same values. Reduced monomials are linearly
independent as functions, since a polynomial of degree less than \(q\)
in each variable vanishing on the whole grid is zero. This follows
by the univariate root bound, one variable at a time.

Fix \(B\) and two terms whose exponent vectors have the same
reductions. The relation \(e_X^q=e_X\) reduces the scalar exponents
to \(\rho(\alpha)\). This suffices when \(j=0\). For \(j>0\), write
\(\beta,\gamma\) for the two projected exponent vectors. They have
the same support and are congruent coordinatewise modulo \(q-1\).

\smallskip
\noindent\emph{The cases \(\Hf,\Hs\).}
Replacing \(v_{X_\ell}\) by \(v_{X_\ell}^q\) increases a positive
exponent by \(q-1\). All larger input counts remain allowed.
Increase both \(\beta\) and \(\gamma\) to their coordinatewise
maximum.

\smallskip
\noindent\emph{The case \(\Hg\).}
Replace \(q\) copies of \(v_{X_\ell}\) with
\(\delta_q(v_{X_\ell})\). This reduces the input count by \(q-1\),
keeping it between \(1\) and \(j\). Whenever an exponent exceeds
the smaller of the two corresponding entries, it is at least \(q\).
Thus both vectors can be decreased to their coordinatewise minimum.

In both arguments the composite after a replacement is the map
\(C_{i',j}\) for the new input count \(i'\). Indeed, its inputs and
outputs are projected, and it sends \(x\tp{i'}\) to \(x\tp{j}\).
Theorem~\ref{thm:linear} gives equality with \(C_{i',j}\) by the
linear relations.

\smallskip
\noindent\emph{The case \(\Hp\).}
Here \(|\beta|=|\gamma|=j\). If \(\beta\ne\gamma\), choose \(h,\ell\)
with \(\beta_h>\gamma_h\) and \(\beta_\ell<\gamma_\ell\). Then
\(\beta_h\ge q\) and \(\beta_\ell\ge1\). Permute the factors and
apply \eqref{eq:opening} to \(q\) copies of \(v_{X_h}\) and one of
\(v_{X_\ell}\). This subtracts \(q-1\) from \(\beta_h\) and adds it
to \(\beta_\ell\). Each step decreases
\(\sum_i|\beta_i-\gamma_i|\) by \(2(q-1)\), so we reach \(\gamma\).

In every case the relations identify any two terms with the same
reduced monomial in a fixed component. Independence of the reduced
monomials forces the sum of their coefficients to vanish separately
for each such class.
\end{proof}

The exponent transfers used for \(\Hp\) work over every finite field.
They give a direct proof of the vanishing ideal statement in the
introduction. A homogeneous polynomial of positive degree that vanishes
at all \(\F_q\)-rational points of \(\mathbb P^{n-1}\) vanishes on
\(\F_q^n\), including the origin. Each transfer changes a monomial
by a monomial multiple of \(t_h^q t_\ell-t_h t_\ell^q\). Thus terms
with the same reduction cancel modulo the ideal of these binomials.
Conversely, each binomial vanishes on \(\F_q^n\) since \(a^q=a\)
for every \(a\in\F_q\).

\section{A single defining identity}\label{sec:one}

For \(\Hp,\Hg,\Hf\), the relations of Theorem~\ref{thm:poly} have
different numbers of projected outputs. Inserting units therefore
allows us to recover each relation from their sum. For \(\Hs\)
we must first express \(F=0\) by an identity in one variable.

\begin{lemma}\label{lem:polarize}
Suppose \(\charac k\ne2\) and \(S=\id\). Then \(F=0\) follows
by formal deduction from the identity
\begin{equation}\label{eq:single}
          \delta(v_X^2)+2v_X\op v_X=0 .
\end{equation}
\end{lemma}
\begin{proof}
First recall why \(S=\id\) implies commutativity. In the convolution
algebra of maps \(\HH\op\HH\to\HH\), the maps \(Sm\) and
\(m\tau(S\op S)\) are both inverses of \(m\). For \(Sm\), apply
the antipode law to \(ab\) and use
\(\Delta(ab)=\Delta(a)\Delta(b)\).
For the other map the two convolution products have values
\[
 \sum a_1b_1S(b_2)S(a_2)=\eps(a)\eps(b)1,\qquad
 \sum S(b_1)S(a_1)a_2b_2=\eps(a)\eps(b)1 .
\]
Uniqueness of the inverse gives \(Sm=m\tau(S\op S)\), hence
\(m=m\tau\).

On projected factors put
\[
 R=-\tfrac12\delta,\qquad
 J=\tfrac12(I_2+\tau I_2).
\]
By \eqref{eq:expand} and \(m\Delta=u\), we have \(\mu R=P\).
Polarize \(R(v^2)=v\op v\) by substituting \(a+b\) for \(v\)
and subtracting the two diagonal terms, with \(Pa=a,\ Pb=b\).
Thus \(2R(ab)=a\op b+b\op a\). Opening both inputs gives
\(R\mu=J\). It remains to prove that the symmetrizer \(J\)
acts as the identity on projected pairs.

The map \(R\) is coassociative, since one obtains coassociativity
of \(\delta\) by applying \(I_3\) to that of \(\Delta\).
Put \(L=(P\op\mu)(R\op P)\). Then
\begin{equation}\label{eq:L}
           L^2=L,\qquad LR=R,\qquad LJ=J .
\end{equation}
In fact, using \(Ra=\sum a_1\op a_2\) and the iterated coproduct
of \(R\), we have
\[
 L^2(a\op b)=\sum a_1\op a_2a_3b=L(a\op b),
 \qquad LR(a)=\sum a_1\op a_2a_3=R(a).
\]
In both sums \(\mu R=P\) contracts the last two factors of the
iterated coproduct. Also \(LJ=LR\mu=R\mu=J\).

Let \(a,b,c\) denote three distinct formal input slots, each
projected by \(P\). Put \(g_a=a\op bc\) and \(h_a=bc\op a\), and
define the other subscripts by cyclic permutation. The sum \(W=g_a+h_a=2R(abc)\)
does not depend on the subscript, and \(LW=W\). Hence
\[
 Lh_a=\tfrac12(g_b+g_c),\qquad
 Lg_a=W-\tfrac12(g_b+g_c).
\]
The first equality uses \(R(bc)=(b\op c+c\op b)/2\).
Subtract the formulas for \(Lg_a\) and \(Lg_b\). Since \(L^2=L\),
\[
 \tfrac14(g_a-g_b)=L^2(g_a-g_b)=L(g_a-g_b)=\tfrac12(g_a-g_b).
\]
Multiplying by \(4\) gives \(g_a=g_b\), and cyclically
\(g_a=g_b=g_c\). Now
\(Lh_a=g_a\) and \(Lg_a=h_a\), so \(h_a=L^2h_a=Lh_a=g_a\).
In the trilinear identity \(a\op bc=bc\op a\), open the last two
inputs and precompose there with \(R\). Since \(\mu R=P\), this
gives \(a\op b=b\op a\) on projected inputs, as required.
\end{proof}

Write \(v=v_X,\ w=v_Y\). For \(k=\F_q\) put
\[
\begin{aligned}
 A_q&=e_X^q-e_X, & B_q&=v^q-v,\\
 D_q&=v\tp{q}\op w-v\op w\tp{q},&
 G_q&=v\tp{q}-\delta_q(v).
\end{aligned}
\]
For \(0\le j\le s\) write
\(\iota_{s,j}(z)=z\op1\tp{s-j}\). In particular
\(\iota_{s,0}(\lambda)=\lambda1\tp{s}\).

\begin{proposition}\label{prop:single}
Let \(s\) be the polynomial output bound in Theorem~\ref{thm:main}
for the given algebra and field. Equating the expression in the
corresponding row to zero gives a basis of the polynomial identities.
In the first three rows, over an infinite field omit \(A_q,B_q,D_q,G_q\)
and the terms containing them.
\begin{equation}\label{eq:packed}
\begin{array}{@{}ll@{}}
 \Hp & \iota_{s,0}(A_q)+\iota_{s,1}(vw)
                    +\iota_{s,2}(\delta v)+D_q ,\\[2pt]
 \Hg & \iota_{s,0}(A_q)+\iota_{s,1}(vw)+G_q ,\\[2pt]
 \Hf & A_q(1\op1)+B_q\op1+\delta v ,\\[2pt]
 \Hs,\ |k|=q & A_q(1\op1)+B_q\op1+\delta(v^2)+2v\op v ,\\[2pt]
 \Hs,\ |k|=\infty & 1\op(Sv-v)+\delta(v^2)+2v\op v .
\end{array}
\end{equation}
\end{proposition}
\begin{proof}
Apply \(P\) in positions \(B\subseteq\sset{s}\) and \(\eps\)
elsewhere. Since \(P\eta=0\) and \(\eps P=0\), this recovers precisely
the terms with projected positions \(B\), stripped of their units.
Over \(\F_q\) the sizes of these sets are \(0,1,2,q+1\) for \(\Hp\),
\(0,1,q\) for \(\Hg\) and \(0,1,2\) for \(\Hf\). Omitting the field
equations leaves the same argument over infinite fields. Opening
the linear terms now gives the first three cases by
Theorem~\ref{thm:poly}.

For \(\Hs\) the projection onto both positions gives
\eqref{eq:single}. Over an infinite field the second position alone
gives \(Sv=v\), hence \(S=\id\) since \(S\eta=\eta\).
Over \(\F_q\) the empty projection gives \(A_q=0\) and the first
position alone gives \(v^q=v\). We show that these identities also
yield \(S=\id\). Put \(R=-\delta/2\). Polarizing \(R(v^2)=v\op v\)
before assuming commutativity gives
\[
                R(ab+ba)=a\op b+b\op a
\]
for projected \(a,b\). Take \(a=v\), \(b=v^{q-1}\). The latter
is projected since \(\eps(v)=0\), and the two powers commute.
Applying \(\mu\) and dividing by two yields \(\mu R(v^q)=v^q\).
Substitution of \(v^q=v\) gives the linear identity \(\mu R(v)=v\).
We can now open the input to obtain \(\mu\delta=-2P\).
By \eqref{eq:expand}, \(m\Delta=u\), whence \(S=\id\) by uniqueness
of the convolution inverse.

In either case Lemma~\ref{lem:polarize} gives \(F=0\), so
Theorem~\ref{thm:poly} applies. Conversely, \eqref{eq:single} holds
in \(\Hs\) by \(x^2=x,\ \delta x=-2x\op x\). All the other terms
vanish by Theorem~\ref{thm:poly}. The displayed expressions give the
claimed upper bounds.
\end{proof}

\begin{remark}\label{rem:antipode}
In characteristic different from two, the quadratic identity
\eqref{eq:single} alone does not formally imply \(S=\id\). In
particular one cannot simply delete \(1\op(Sv-v)\) in the last
row of \eqref{eq:packed}.

To see this, interpret the formal Hopf object in the \(k\)-linear
symmetric monoidal category of modules over \(A=k[t]\), with tensor
product over \(A\). Set \(M=k(t)/A\). For \(m,n\in M\), choose
\(0\ne a\in A\) with \(am=0\). Multiplication by \(a\) on \(M\)
is surjective, so \(n=ay\) for some \(y\). Hence
\(m\otimes_A n=am\otimes_A y=0\). Give the square-zero extension
\(B=A\oplus M\) the structure maps
\[
 \Delta(a+m)=a(1\op1)+m\op1+1\op m,\qquad
 \eps(a+m)=a,\qquad S(a+m)=a-m .
\]
The product of the coproducts of two elements of \(M\) is zero
since \(M^2=0\) and \(M\otimes_A M=0\). Thus \(\Delta\) is
multiplicative. Coassociativity, the counit laws and the antipode
laws follow on \(1\) and the primitive elements of \(M\).
Every projected element lies in \(M\), so both terms of
\eqref{eq:single} vanish, yet \(S\) negates the nonzero class of
\(1/t\). All formal rules are sound in this interpretation with
variables ranging over \(B\), since pure tensors generate each
tensor power over \(A\). In the finite field case \(v^q=v\)
fails on every nonzero \(v\in M\).
\end{remark}

\begin{example}\label{ex:F2}
Let \(k=\F_2\) and \(a=e_X^2+e_X\). The three bases become
\[
\begin{aligned}
 \Hp\quad & a\,1\tp{3}+vw\op1\op1+\delta v\op1
                     +v\op v\op w+v\op w\op w=0,\\
 \Hg\quad & a\,1\tp{2}+vw\op1+v\op v+\delta v=0,\\
 \Hf\quad & a\,1\tp{2}+(v^2+v)\op1+\delta v=0 .
\end{aligned}
\]
Applying \(P\op P\) to the second and third identities gives
\(\delta v=v\tp{2}\) and \(\delta v=0\), respectively. Applying
\(P\op P\op\eps\) to the first gives \(\delta v=0\).
\end{example}

\section{Lower bounds}\label{sec:lower}

To prove a lower bound, we shall exhibit an evaluation on which all
identities below the bound hold and a particular identity of \(H\)
fails. Since the rules allow us to open inputs, closure under
substitution alone is insufficient.

\subsection{Extension of coefficients}
Fix a finite-dimensional Hopf algebra \(K\) over \(k\).
For a commutative \(k\)-algebra \(C\), write \(K_C=C\otimes_k K\).
Tensor powers of \(K_C\) are taken over \(C\).
For \(U\subseteq K_C\), an identity holds on \(U\) if it holds
when all its variables take values in \(U\). We do not require \(U\)
to be a Hopf subalgebra.

\begin{lemma}\label{lem:test}
Suppose that every one-output expression evaluated on \(U\) takes
values in \(U\). Suppose also that for every \(j,s\), a \(C\)-linear
map \(K_C\tp{j}\to K_C\tp{s}\) which vanishes on all
\(u_1\op\cdots\op u_j\) with \(u_i\in U\) is zero. Then the
identities holding on \(U\) are closed under the rules of
Section~\ref{sec:rules}.
\end{lemma}
\begin{proof}
The Hopf relations hold over \(C\). Linear combination, composition
and tensor product preserve equality. The first hypothesis makes
every uniform substitution sound.
When opening \(j\) inputs, first fix the other parameters in \(U\).
The difference of the resulting maps is \(C\)-linear and vanishes
on every tensor of \(j\) elements of \(U\). The second hypothesis
makes it zero on the whole tensor power. Thus one may evaluate
the open inputs on arbitrary tensors, even those outside the span
of tensors from \(U\).
\end{proof}

Let \(K\) have basis \(1,x\) as in Lemma~\ref{lem:classification}.
For an ideal \(M\) of \(C\) put
\begin{equation}\label{eq:U}
       U(C,M)=\{z1+t x\mid z\in k,\ t\in M\}.
\end{equation}
The first hypothesis always holds. In the normal form
\eqref{eq:normalmono}, the coefficient of \(1\) depends only on the
scalar coordinates, and every contribution to the coefficient of
\(x\) has a factor in \(M\). This use of the normal form is valid
over \(C\) since its linear identities persist under scalar extension.
If \(M=C\), the second hypothesis follows because \(U\) contains
the basis \(1,x\).

This construction tests formal deductions. The variables range
only over \(U\), and tensors are taken over \(C\). A failure on \(U\)
need not give a counterexample to implication in Hopf algebras
over \(k\).

\subsection{Variables}
\begin{proposition}\label{prop:unary}
For \(H\in\{\Hp,\Hg\}\) in characteristic two, \(v_Xv_Y=0\)
is not derivable from the one-variable identities of \(H\) under
the rules of Section~\ref{sec:rules}.
\end{proposition}
\begin{proof}
Take \(K=\Hf\) and
\[
 C=k[T_1,T_2,\ldots]/(T_i^2\mid i\ge1),\qquad
 M=(T_1,T_2,\ldots)\subset C .
\]
Every \(t\in M\) satisfies \(t^2=0\) by characteristic two, whereas
\(T_1T_2\ne0\). To verify the second hypothesis of Lemma~\ref{lem:test}, let
\(D\colon K_C\tp{j}\to K_C\tp{s}\) vanish on tensors from \(U(C,M)\).
All entries of its matrix involve only finitely many \(T_i\).
For a basis tensor \(E_A\), choose distinct indices \(i_a\), \(a\in A\),
outside that finite set. Replacing the \(x\) in position \(a\) by
\(T_{i_a}x\) gives
\[
          \left(\prod_{a\in A}T_{i_a}\right)D(E_A)=0.
\]
The square-free monomials form a \(k\)-basis of \(C\). Multiplication
by this product is therefore injective on the subalgebra generated
by the original finite set of indeterminates. It follows
that \(D(E_A)=0\) for every \(A\).

Let \(f(X)=0\) be any identity of the stated kind. Separate all
occurrences of \(X\) and use the common linear normal form in
Theorem~\ref{thm:linear}. At \(X=z1+t x\in U(C,M)\), all terms
with at least two projected inputs vanish because \(t^2=0\).
A term with one projected input and more than one projected output
also vanishes, since \(\delta=0\) in \(\Hf\). Only the empty pair
and pairs with \(i=j=1\) remain. For each fixed singleton output
position the latter terms have combined coefficient \(t\,h(z)\)
for some polynomial \(h\).

In both \(\Hp\) and \(\Hg\), exactly the same terms contribute to
the empty and singleton output positions, since \(\mu=0\).
Evaluating \(f\) at \(z1\) and \(z1+x\) in the original algebra
shows that the empty coefficient and every \(h(z)\) vanish for
every \(z\in k\). Thus \(f=0\) holds on \(U(C,M)\). But
\[
                   (T_1 x)(T_2 x)=T_1T_2 x\ne0 .
\]
Lemma~\ref{lem:test} proves the assertion.
\end{proof}

The last inequality uses only two indeterminates. The supply of
fresh indices is needed because the number of inputs to be opened
is unrestricted. For \(\Hf,\Hs\) at least one variable is necessary,
since closed diagrams give the same scalar multiples of tensors of
units in every Hopf algebra.

\subsection{Outputs and degrees over finite fields}
\begin{proposition}\label{prop:finitelower}
Let \(k=\F_q\). Every formal polynomial basis of \(\Hp\) contains
an identity with at least two variables, at least \(q+1\) outputs
and total degree at least \(q+1\), all in that same identity.
Every such basis of \(\Hg\) contains an identity with at least \(q\)
outputs and degree at least \(q\). For \(\Hf,\Hs\) every such basis
contains an identity of degree at least \(q\).
\end{proposition}
\begin{proof}
Use \(K=H,\ C=k[T],\ M=C\) in \eqref{eq:U}. Fix the scalar
coordinates \(z_i\in k\) of the arguments. The coefficient of \(E_B\)
is a polynomial in \(t_1,\ldots,t_n\), where \(j=|B|\).
A valid identity says that this polynomial vanishes on \(k^n\).
We determine when it must be the zero polynomial, so that the
identity continues to hold for \(t_i\in k[T]\).

For \(\Hg\) all monomials in this coefficient have degree at most
\(j\) by \eqref{eq:linearbasis}. If there are fewer than \(q\)
outputs, each individual degree is less than \(q\). All coefficients
therefore vanish formally by the root bound. The same argument
applies to any number of outputs if the total degree of the
identity is less than \(q\), for each of \(\Hg,\Hf,\Hs\).
On the other hand, at \(v=Tx\) the values of \(G_q\) in \(\Hg\)
and \(B_q\) in \(\Hf,\Hs\) are respectively
\[
            (T^q-T)x\tp{q},\qquad (T^q-T)x .
\]
Both are nonzero. In particular, for \(\Hg\) every identity with
fewer than \(q\) outputs \emph{or} degree less than \(q\) holds on
the same \(U(C,C)\). Lemma~\ref{lem:test} shows that their union
cannot imply \(G_q=0\). The failure of \(B_q=0\) gives the degree
bound for \(\Hf,\Hs\).

For \(\Hp\), a coefficient at \(j\) projected positions is homogeneous
of degree \(j\) in the \(t_i\), or zero. Evaluation is injective on
homogeneous polynomials of degree \(j\le q\). Only \(j=q\) needs
explanation. At that degree the pure powers \(t_i^q\) reduce to the
distinct linear terms \(t_i\), and all other monomials are already
reduced and of degree \(q\). Thus no two monomials have the same
reduction. Every identity with at most \(q\) outputs therefore holds
on \(U(C,C)\). The same is true of every identity of total degree
at most \(q\), since no component with \(j>q\) occurs in that degree.

Now let \(f(X)=0\) be any one-variable identity of \(\Hp\), with
no restriction on its degree or its outputs. For \(X=z1+t x\) the
coefficient of \(E_B\) in \(f(X)\) has the form
\[
                         c_B(z)t^{|B|}.
\]
Indeed every term of \eqref{eq:normalmono} has \(i=j=|B|\).
Evaluation at \(t=1\) gives \(c_B(z)=0\) for every \(z\in k\).
Hence the identity still holds for \(t\in k[T]\).

All three classes of identities hold on the \emph{same} \(U(C,C)\).
But for \(v=Tx\) and \(w=x\) we have
\[
                 D_q=(T^q-T)x\tp{q+1}\ne0 .
\]
By Lemma~\ref{lem:test} even their union cannot imply \(D_q=0\)
by formal deduction. A basis must contain an identity outside this
union, proving all three bounds at once.
\end{proof}

For \(\Hg\) the analogous assertion with all three bounds is false.
In the basis from Theorem~\ref{thm:poly}, the only two-variable
relation is \(v_Xv_Y=0\), with one output, while \(G_q=0\) has
\(q\) outputs and only one variable.

\subsection{A criterion for completing a basis}
Let \(k=\F_q\) have characteristic two. For \(H=\Hp,\Hg\) let
\(\Lambda_H\) consist of the linear identities of \(H\) and the
scalar law \(e_X^q=e_X\). Write \(\mathcal I_H(n,s)\) for the space
of differences representing polynomial identities of \(H\) in \(n\)
variables with \(s\) outputs. Put
\[
 J_H(n,s)=\mathcal I_H(n,s)\big/
 \{f\in\mathcal I_H(n,s):\Lambda_H\vdash f=0\}.
\]
The denominator is a vector subspace by linearity of deduction.
Multiplication by counit coordinates makes the quotient a module over
\[
 \mathcal R_n=k[z_1,\ldots,z_n]/(z_1^q-z_1,\ldots,z_n^q-z_n),
 \qquad z_i=e_{X_i}.
\]
This is the algebra of functions \(k^n\to k\).

\begin{proposition}\label{prop:firstrelations}
For \(n\ge1\), \(J_{\Hp}(n,s)=0\) for \(s\le q\) and
\(J_{\Hg}(n,s)=0\) for \(s<q\). At the next output count these are
free \(\mathcal R_n\)-modules with the following bases, where
\(v_i=P(X_i)\).
\[
\begin{array}{@{}ll@{}}
 J_{\Hp}(n,q+1)&
  v_i\tp{q}\op v_l-v_i\op v_l\tp{q}
                   \quad(1\le i<l\le n),\\[2pt]
 J_{\Hg}(n,q)&
  v_i\tp{q}-\delta_q(v_i)
                   \quad(1\le i\le n).
\end{array}
\]
Their dimensions over \(k\) are \(q^n\binom n2\) and \(nq^n\),
respectively. In the one-variable primitive case
\(J_{\Hp}(1,s)=0\) for every \(s\).
\end{proposition}

\begin{proof}
Reduce only the scalar exponents in \eqref{eq:normalmono}.
Each block gives a formal polynomial in the \(t_i\) over
\(\mathcal R_n\). To prove uniqueness take \(C=M=k[T_1,\ldots,T_n]\)
and evaluate on \(z_i1+T_i x\) for each \(z\in k^n\). By
Lemma~\ref{lem:test} the linear identities, the scalar law and
all their consequences hold on \(U(C,C)\). Comparing coefficients
of the independent indeterminates \(T_i\) now gives equality at
each \(z\). Conversely, coefficients agreeing at each \(z\) have
identical reduced representatives by the scalar law.

The injectivity argument in the proof of
Proposition~\ref{prop:finitelower} gives the vanishing assertions.
For one variable in \(\Hp\), the only possible power in the block
indexed by \(B\) is \(t^{|B|}\), whose coefficient vanishes upon
setting \(t=1\). At the indicated output counts only the fully
projected block can contribute. For \(\Hg\) the possible monomials
have degrees from \(1\) to \(q\), so the only
collisions under reduction are \(t_i^q\) with \(t_i\). For \(\Hp\)
all monomials have degree \(q+1\). Those having an exponent at least
\(q\) are the pure powers \(t_i^{q+1}\) and the monomials
\(t_i^q t_l\), \(i\ne l\). Each pure power is the only monomial
of degree \(q+1\) on its support, and reduction preserves support.
For \(i\ne l\) precisely
\(t_i^q t_l\) and \(t_i t_l^q\) reduce to \(t_i t_l\). All remaining
monomials are already reduced. In either algebra a relation must
have opposite coefficients on each coincident pair and zero
coefficients elsewhere. Each difference has coefficient \(1\) on
a monomial appearing in no other difference. This proves independence
over \(\mathcal R_n\) and gives the stated bases. Finally,
\(\dim_k\mathcal R_n=q^n\).
\end{proof}

For \(B\subseteq\sset{s}\) write \(\pi_B\) for the map applying
\(P\) in positions belonging to \(B\) and \(\eps\) elsewhere, keeping
the surviving factors in their original order. Thus \(\pi_B\) has
\(|B|\) outputs, whereas \(p_B\) restores units in the other positions.

\begin{theorem}\label{thm:criterion}
Take \((H,r)=(\Hp,q+1)\) or \((\Hg,q)\). Let \(\Sigma\) be any
family of polynomial identities of \(H\), with no bound on their
numbers of variables or outputs. Then \(\Lambda_H\cup\Sigma\) is
a formal basis if and only if some \(f=0\) in \(\Sigma\), say in
\(n\) variables with \(s\) outputs, satisfies
\begin{equation}\label{eq:criterion}
  [\pi_B f]\ne0\quad\text{in }J_H(n,r)
  \quad\text{for some } B\subseteq\sset{s},\quad |B|=r .
\end{equation}
\end{theorem}
\begin{proof}
Suppose first that \eqref{eq:criterion} holds. We may apply
\(\pi_B\) and rename \(\pi_B f\) as \(f\). Work modulo the
consequences of \(\Lambda_H\).
For \(H=\Hp\), Proposition~\ref{prop:firstrelations} gives
\[
 f\equiv\sum_{i<l}c_{il}(z)
       (v_i\tp{q}\op v_l-v_i\op v_l\tp{q}),
 \qquad c_{il}\in\mathcal R_n .
\]
Choose \(a\in k^n\) and \(i<l\) with \(c_{il}(a)\ne0\).
Substitute \(a_i1+v_X\) for \(X_i\), \(a_l1+v_Y\) for \(X_l\)
and \(a_m1\) for every other \(X_m\). The counit coordinates become
\(a\), and only the chosen pair survives. Hence \(f=0\) yields
\(c_{il}(a)D_q=0\), and division by this scalar gives \(D_q=0\).

For \(H=\Hg\) write \(f\equiv\sum_i c_i(z)(v_i\tp{q}-\delta_q(v_i))\).
Choose \(c_i(a)\ne0\) and retain only \(v_X\) in position \(i\).
The same substitution gives \(c_i(a)G_q=0\).
Theorem~\ref{thm:poly} now applies in both cases.

Conversely, suppose that \eqref{eq:criterion} fails for every member
of \(\Sigma\). We use the evaluation of Proposition~\ref{prop:finitelower}
on \(U=U(C,C)\), with \(C=k[T]\) and \(K=H\). Write
\[
 V_s=H_C\tp{s},\qquad
 W_s=\operatorname{span}_C\{E_A:A\subseteq\sset{s},\ |A|>r\}
       \subseteq V_s.
\]
For each premise \(f=0\) in \(\Sigma\), every \(\pi_B f\) with
\(|B|\le r\) is zero modulo \(\Lambda_H\). This follows from our
assumption for \(|B|=r\) and from
Proposition~\ref{prop:firstrelations} for \(|B|<r\).
Identities without variables are universal. By Lemma~\ref{lem:test}
all these projections vanish on \(U\). Thus \(f\) takes values in
\(W_s\) there. The same holds for the premises in \(\Lambda_H\),
which vanish on \(U\).

We verify that every formal consequence has the same property.
For a difference \(D\) of type \((a,s)\) with parameters, require
\[
                       D(V_a)\subseteq W_s
\]
whenever the parameters are evaluated in \(U\). Every expression
\(L\) of type \((b,c)\) with parameters satisfies \(L(W_b)\subseteq
W_c\). Indeed, regard each occurrence of a parameter as a separate
input and expand it in the basis \(1,x\). In the rows for \(\Hp\)
and \(\Hg\) in Theorem~\ref{thm:linear} each nonzero block has
\(j\ge i\).
Thus an input with more than \(r\) projected factors can have no
nonzero component with at most \(r\) projected outputs.

This proves closure under postcomposition. Precomposition and linear
combination preserve the condition immediately. It is also preserved
by tensoring on either side, since
\[
              W_b\op V_c+V_b\op W_c\subseteq W_{b+c}.
\]
These operations allow replacement in any context. Substitution
for a parameter is valid because one-output expressions preserve
\(U\). Finally, open \(h\) inputs and fix the remaining parameters.
After composing the resulting difference with \(V_s\to V_s/W_s\),
we get zero on every
\(y\op u_1\op\cdots\op u_h\) with \(y\in V_a\) and \(u_i\in U\).
These tensors generate \(V_{a+h}\) over \(C\), since \(1,x\in U\).
Thus the condition survives opening inputs and supplying them jointly
by an arbitrary expression.

But \(W_r=0\). For \(\Hp\), evaluation of \(D_q\) at \(v=Tx,w=x\)
gives \((T^q-T)x\tp{r}\ne0\). For \(\Hg\), \(G_q\) at \(v=Tx\)
has the same nonzero value. The corresponding identity cannot be
derived, proving necessity.
\end{proof}

\begin{corollary}\label{cor:criticalquotient}
With \(H,r\) as in Theorem~\ref{thm:criterion}, the identities for
which every projection in \eqref{eq:criterion} has zero class form
the largest proper family of identities of \(H\) containing
\(\Lambda_H\) and closed under formal deduction. Write
\(\mathcal N_H(n,s)\) for its part in \(\mathcal I_H(n,s)\).
For \(n\ge1\) and \(s\ge0\) there is an \(\mathcal R_n\)-linear
isomorphism
\[
 \mathcal I_H(n,s)/\mathcal N_H(n,s)
        \ \cong\ \bigoplus_{\substack{B\subseteq\sset{s}\\ |B|=r}} J_H(n,r).
\]
Its rank is \(\binom{s}{r}\binom{n}{2}\) for \(\Hp\) and
\(\binom{s}{r}n\) for \(\Hg\), with \(\binom{s}{r}=0\) for \(s<r\).
\end{corollary}
\begin{proof}
By the theorem, the indicated family does not generate all identities.
If its closure contained a relation satisfying \eqref{eq:criterion},
it would generate all of them. Hence it is closed. Every proper
closed family containing \(\Lambda_H\) lies in it by the same theorem.
The map \(f\mapsto([\pi_B f])_B\) has kernel \(\mathcal N_H(n,s)\)
and commutes with multiplication by each \(z_i=e_{X_i}\). Since
\(z_i^q-z_i\) annihilates the target, the induced map on the quotient
is \(\mathcal R_n\)-linear. To reach one summand, choose a fully
projected representative there, as in
Proposition~\ref{prop:firstrelations}, and insert units outside
\(B\). Every other projection onto \(r\) positions kills this
representative. This proves surjectivity, including the empty direct
sum for \(s<r\). The ranks follow from the same proposition.
\end{proof}

\begin{example}\label{ex:criterion}
For \(\Hp\) over \(\F_q\), let \(Z\) be a fresh variable. Consider
the two identities
\[
             D_q\op Z=0,\qquad D_q\op P(Z)=0.
\]
Both have \(q+2\) outputs. The first completes \(\Lambda_{\Hp}\)
to a basis, since setting \(Z=1\) and applying the counit in the
last position recovers \(D_q=0\). In the second identity every
factor is projected. Applying the counit in any one position
therefore gives zero already by the Hopf axioms. By
Theorem~\ref{thm:criterion}, the second identity cannot complete
\(\Lambda_{\Hp}\) to a basis.
\end{example}

Generation by substitution also differs from module generation.
For \(\Hg\), with \(X=X_1\), the relation \(z_1G_q=0\) gives
\(G_q=0\) on replacing \(X\) by \(1+v_X\). Its class cannot
generate \(J_{\Hg}(1,q)\) as an \(\mathcal R_1\)-module, since
\(z_1\) vanishes at zero and is therefore not a unit.

\begin{proof}[Proof of Theorem~\ref{thm:main}]
Propositions~\ref{prop:linearoptimal} and \ref{prop:single} give
the linear minima and the polynomial upper bounds. The variable
bounds follow from Proposition~\ref{prop:unary} and the observation
after it. Over finite fields Proposition~\ref{prop:finitelower}
leaves only the output bounds for \(\Hf,\Hs\).

Every identity of \(k^{C_2}\) with at most one output holds in
\(k^G\) for \(G=C_2\times C_2\). Restriction to subgroups of order
two commutes with evaluation even for repeated arguments. These
maps separate functions and fix scalars. Since \(k^G\) fails \(F=0\),
both \(\Hf\) and \(\Hs\) require two outputs over any field.

For \(\Hp,\Hg\) the one-output normal forms coincide, even after
repeating arguments. Only the empty pair and \(i=j=1\) occur.
Thus the one-output identities of \(\Hp\) hold in \(\Hg\), where
\(\delta=0\) fails. The scalar identities of \(\Hg\) depend only on
counit values, so they hold in \(\Hf\), where \(\mu=0\) fails.

Over any field, an identity of degree at most one is a sum of
a constant and linear terms, one per variable. Evaluation at zero
and then with just one variable nonzero separates these terms.
For \(\Hp,\Hg\) Proposition~\ref{prop:unary} therefore rules out a
basis of degree at most one. For \(\Hs\), the proof of
Proposition~\ref{prop:linearoptimal} shows that \(kG\) satisfies
all its one-input linear identities, yet fails \(F=0\). Degree zero
cannot suffice for \(\Hf\), since closed diagrams give only universal
identities.
\end{proof}

\section{Dimensions of polynomial function spaces}\label{sec:count}
Let \(\Poly_H(n,s,d)\) be the space of functions
\(H^n\to H\tp{s}\) represented by polynomial expressions of degree
at most \(d\). We allow \(d=\infty\) when no degree bound is imposed.

Assume first that \(k=\F_q\), and put \(Q=\{0,\ldots,q-1\}\).
For \(\gamma\in Q^n\) write \(|\gamma|=\sum_\ell\gamma_\ell\).
A reduced monomial of degree \(w>0\) in the augmentation coordinates
can come from degrees \(w,w+q-1,w+2(q-1),\ldots\). In a component
with \(j\ge1\) projected outputs, let \(b_H(j,w)\) be the least
possible degree before reduction. Equivalently, it is the least
\(i\) satisfying
\begin{equation}\label{eq:cost}
    (i,j)\ \text{is allowed},\qquad
    i\ge w,\qquad i\equiv w\pmod {q-1}.
\end{equation}
Put \(b_H(j,w)=\infty\) when there is no such integer.
More explicitly,
\[
\begin{array}{@{}lll@{}}
\toprule
H& b_H(j,w) & \text{condition for finiteness}\\
\midrule
\Hp & j & w\le j,\quad w\equiv j\pmod{q-1}\\
\Hg & w & w\le j\\
\Hf & w+(q-1)\max\{0,\lceil(j-w)/(q-1)\rceil\} & \text{always}\\
\Hs & w & \text{always}\\
\bottomrule
\end{array}
\]
For \(\ell\in\mathbb Z\) set \(N_n(\ell)=\#\{\alpha\in Q^n:|\alpha|\le\ell\}\),
and put \(N_n(\infty)=q^n\).

\begin{proposition}\label{prop:count}
For \(n,s\ge0\) and \(d\in\nn\cup\{\infty\}\),
\begin{equation}\label{eq:dimensions}
 \dim_k\Poly_H(n,s,d)=N_n(d)+
 \sum_{j=1}^{s}\binom sj
 \sum_{\substack{\beta\in Q^n\setminus\{0\}\\ b_H(j,|\beta|)<\infty}}
     N_n\bigl(d-b_H(j,|\beta|)\bigr).
\end{equation}
Here \(\infty-b=\infty\) for finite \(b\).
\end{proposition}
\begin{proof}
The component \(B=\varnothing\) contributes the \(N_n(d)\) reduced
monomials \(z^\alpha\) of degree at most \(d\). Fix \(B\) with
\(|B|=j>0\) and a reduced monomial \(z^\alpha t^\beta\), \(\beta\ne0\).
Reduction preserves support, and increasing any positive entry of
\(\beta\) by a multiple of \(q-1\) leaves the reduction unchanged.
Thus \eqref{eq:normalmono} realizes the monomial precisely when
\(b_H(j,|\beta|)\) is finite. Its least total degree is
\(|\alpha|+b_H(j,|\beta|)\). This leaves
\(N_n(d-b_H(j,|\beta|))\) choices for \(\alpha\). Independence of
the reduced monomials and of the \(\binom sj\) choices of \(E_B\)
gives \eqref{eq:dimensions}.
\end{proof}

\begin{corollary}\label{cor:incomparable}
Let \(k=\F_q\) have characteristic two. Identify the underlying
algebras of \(\Hp\) and \(\Hg\) with \(D=k[x]/(x^2)\) using
\(\Delta_0\) and \(\Delta_1\), respectively. For all \(n,s,d\),
as subspaces of the functions \(D^n\to D\tp{s}\),
\[
                  \Poly_{\Hp}(n,s,d)\subseteq\Poly_{\Hg}(n,s,d).
\]
If \(n\ge1\) and \(s\ge2\), the inclusion is strict precisely in
the two ranges shown below.
\[
 \begin{array}{ll}
    q=2   & 1\le d<n+s,\\
    q>2   & 1\le d\le\infty.
 \end{array}
\]
In particular over \(\F_2\) the unrestricted spaces coincide, with
\[
 \dim\Poly_{\Hp}(n,s,\infty)
 =\dim\Poly_{\Hg}(n,s,\infty)
 =2^n\left(1+\sum_{j=1}^{s}\binom sj
             \sum_{i=1}^{\min(j,n)}\binom ni\right).
\]
The two sets of polynomial identities are incomparable for every
such \(q\).
\end{corollary}
\begin{proof}
Use the same coordinates \(z_i,t_i\) and tensors \(E_B\) in both
algebras. Every term \(z^\alpha t^\beta E_B\) admitted for \(\Hp\)
is admitted for \(\Hg\) in at most the same degree. Indeed, if
\(j=|B|>0\), the condition for \(\Hp\) implies
\[
          b_{\Hg}(j,|\beta|)=|\beta|\le j=b_{\Hp}(j,|\beta|).
\]
For \(j=0\) the scalar parts agree. This proves inclusion and also
gives equality when \(n=0\), \(s\le1\) or \(d=0\).

Suppose \(n\ge1,\ s\ge2\). If \(q>2\), the function
\(t_1 E_{\{1,2\}}\) is represented in \(\Hg\) by \(\delta v_{X_1}\)
with units appended. In \(\Hp\) a monomial contributing to this
component must have augmentation degree two before reduction.
Since \(2\not\equiv1\pmod{q-1}\), none reduces to \(t_1\).
Independence of reduced monomials excludes the function in every
degree.

For \(q=2\) both lists of monomials are given by
\(1\le|\beta|\le j\) in a component of size \(j>0\). Thus the
unrestricted spaces are equal. Counting binary vectors of weight
\(i\) gives the displayed dimension. Each monomial for \(\Hp\)
has a representative of degree at most \(n+s\). Conversely, if
\(1\le d<n+s\), choose \(j=\min(s,d+1)\), a set \(B\) of size
\(j\), and a binary vector \(\alpha\) of weight \(d+1-j\).
Such a vector exists since \(0\le d+1-j\le n\). The function
\(z^\alpha t_1 E_B\) has least degree \(d+1\) in \(\Hp\) and
\(d+2-j\le d\) in \(\Hg\), as \(j\ge2\).

Finally, \(\delta v_X=0\) holds in \(\Hp\) and fails in \(\Hg\),
whereas \(G_q=0\) holds in \(\Hg\) and fails in \(\Hp\) at \(X=x\).
Thus even when the images of evaluation coincide, the kernels can
be incomparable.
\end{proof}

For example, over \(\F_2\) and with one variable and two outputs,
degree one gives dimensions \(4\) and \(5\) for \(\Hp\) and \(\Hg\).
The extra function is \(t_1 E_{\{1,2\}}\).

Over an infinite field the exponents need no reduction. For finite
\(d\) we obtain
\[
 \dim_k\Poly_H(n,s,d)=\binom{n+d}{n}+
 \sum_{j=1}^s\binom sj
 \sum_{\substack{1\le i\le d\\(i,j)\text{ allowed}}}
 \binom{n+i-1}{i}\binom{n+d-i}{n}.
\]
Indeed there are \(\binom{n+i-1}{i}\) monomials of degree \(i\) in the
\(t\)-coordinates and \(\binom{n+d-i}{n}\) of degree at most \(d-i\)
in the \(z\)-coordinates.

\section{Implication over a fixed field}\label{sec:semantic}

A semantic basis is tested on Hopf algebras over \(k\) of arbitrary
dimension. The tensor products in this section are all over \(k\).
The distinction from formal deduction already arises for \(\Hp\).

\begin{proposition}\label{prop:semprimitive}
In characteristic two the identity
\begin{equation}\label{eq:semprimitive}
                    v_X^2\op1+\delta(v_X)=0
\end{equation}
is a semantic basis of the polynomial identities of \(\Hp\).
Its triple \((1,2,2)\) is least in every coordinate.
\end{proposition}

\begin{proof}
The identity holds in \(\Hp\). Suppose a Hopf algebra \(K\) over
\(k\) satisfies it, and set \(V=\Ker\eps_K\). Every \(v\in V\)
occurs as \(v_X\). Applying \(\id\op\eps_K\) yields \(v^2=0\),
so \(\delta v=0\) as well. Thus every element of \(V\) is
primitive. For \(v,w\in V\) the product \(vw\) also belongs to
\(V\). Comparing \(\Delta(vw)\) with \(\Delta(v)\Delta(w)\) gives
\[
                       v\op w+w\op v=0 .
\]
If \(v,w\) were linearly independent, a functional taking \(v\)
to \(1\) and \(w\) to \(0\) would give \(w=0\) on application to
the first factor. Hence \(\dim_k V\le1\). For \(V=0\) we get
\(K=k\). Otherwise a generator of \(V\) is primitive and square-zero,
so \(K\cong\Hp\). Both satisfy every identity of \(\Hp\), since
\(k1\) is a Hopf subalgebra of \(\Hp\).

An identity without variables is universal. The one-output
identities of \(\Hp\) hold in \(\Hg\), which fails \(\delta=0\).
Every identity of degree at most one splits into a constant and
one-input identities by setting all but one argument to zero.
Those of \(\Hp\) hold in \(\Hf\) by the proof of
Proposition~\ref{prop:linearoptimal}, but \(\Hf\) fails \(\mu=0\).
These examples prove the three lower bounds.
\end{proof}

Let \(\Sigma\) be the set of all one-variable identities of
\(\Hp\). Proposition~\ref{prop:semprimitive} and
Proposition~\ref{prop:unary} give, respectively,
\[
      \Sigma\models_k v_Xv_Y=0,\qquad
      \Sigma\nvdash v_Xv_Y=0 .
\]
The proof of nonderivability restricts the variables to \(U(C,M)\)
in~\eqref{eq:U} and takes tensor powers of \(K_C\) over \(C\).

\begin{theorem}\label{thm:semantic}
For linear identities the optimal pairs for semantic bases are those
of Theorem~\ref{thm:main}. For polynomial identities the table lists
all minimal triples for semantic bases, ordered coordinatewise.
Each listed triple is attained by one identity.
\[
\begin{array}{@{}lcc@{}}
\toprule
 H & |k|=q & |k|=\infty\\
\midrule
 \Hp &(1,2,2)&(1,2,2)\\
 \Hg &(1,q,q)&(1,2,2)\ \text{and}\ (2,1,2)\\
 \Hf &(1,2,q)&(1,2,1)\\
 \Hs &(1,2,2)&(1,2,2)\\
\bottomrule
\end{array}
\]
For \(\Hg\) over an infinite field the two minimal triples are
incomparable. In every other case the triple is least.
Over \(\F_q\), every semantic polynomial basis of \(\Hg\) contains
an identity with at least \(q\) outputs and total degree at least \(q\).
\end{theorem}

\begin{proof}
Every formal basis is a semantic basis. The lower bounds in
Proposition~\ref{prop:linearoptimal} all use Hopf algebras over \(k\),
so they apply to semantic bases as well. This proves the linear
assertion. For polynomial identities the case of \(\Hp\) is
Proposition~\ref{prop:semprimitive}.

Write \(v=v_X\). For a test algebra \(K\), put \(V=\Ker\eps_K\).
As \(X\) varies, \(v\) ranges over \(V\). The identity \(F=0\)
forces \(\dim_k V\le1\) by the functional argument above.
Whenever this dimension bound holds, \(K=k\) or
Lemma~\ref{lem:classification} applies. Conversely, \(k\) satisfies
the identities of every Hopf algebra since the unit embeds it as a
Hopf subalgebra.

Put \(G=C_2\times C_2\). As in the proof of Theorem~\ref{thm:main},
restriction to subgroups of order two shows that \(k^G\) satisfies
every identity of \(k^{C_2}\) with at most one output, but fails
\(F=0\). Hence \(\Hf,\Hs\) require two outputs. Each algebra requires
at least one variable.

\smallskip
\noindent\emph{Characteristic different from two.}
For \(\Hs\) we use \eqref{eq:single} alone, written as
\[
                       \delta(v^2)=-2v\op v .
\]
It holds in \(\Hs\) since \(x^2=x\) and \(\delta x=-2x\op x\).
Suppose it holds in \(K\). The reduced coproduct is coassociative
by projection of the coassociativity law for \(\Delta\).
Evaluating \((\delta\op\id)\delta=(\id\op\delta)\delta\) at
\(v^2\in V\) and dividing by \(-2\) gives
\[
                         \delta(v)\op v=v\op\delta(v).
\]
For \(v\ne0\) choose a linear functional \(\lambda\) on \(V\) with
\(\lambda(v)=1\). Applying \(\lambda\) in the first and last positions
in turn gives
\[
   \delta(v)\in (kv\op V)\cap(V\op kv)=k(v\op v).
\]
Write \(\delta(v)=c_v v\op v\). For independent \(v,w\),
linearity gives
\[
 c_{v+w}(v+w)\op(v+w)=c_v v\op v+c_w w\op w .
\]
Comparison of the \(v\op w\) coefficients gives \(c_{v+w}=0\),
and then \(c_v=c_w=0\). If \(\dim V\ge2\), every nonzero \(v\)
belongs to an independent pair, so \(\delta=0\). This contradicts
\eqref{eq:single} for any \(v\ne0\). Hence \(K=k\) or \(K\cong\Hs\).
The functional \(\lambda\) is available in a Hopf algebra over the
field \(k\). Remark~\ref{rem:antipode} shows why the same quadratic
identity alone cannot give \(S=\id\) by formal deduction.

Finally \(kG\) satisfies every one-input linear identity of \(\Hs\),
hence every identity of degree at most one, but fails \(F=0\).
This proves the degree bound.

\smallskip
\noindent\emph{Finite fields of characteristic two.}
For \(\Hg\) and \(\Hf\), respectively, take the single equations
\begin{equation}\label{eq:semfinite}
        v\tp{q}=\delta_q(v),\qquad
        (v^q-v)\op1+\delta v=0 .
\end{equation}
Both hold in their respective algebras by Theorem~\ref{thm:poly}.
For the first equation the map \(v\mapsto v\tp{q}\) on \(V\)
must be additive, since \(\delta_q\) is linear.
If \(v,w\) were independent, take functionals \(\lambda,\nu\)
with values \((1,0)\) and \((0,1)\), respectively, on \((v,w)\).
Then \(\lambda\tp{q-1}\op\nu\) gives \(1\) on \((v+w)\tp{q}\)
and \(0\) on \(v\tp{q}+w\tp{q}\). Thus \(\dim V\le1\).
The equation fails at \(x\) in both \(\Hp\) and \(\Hf\), where
\(\delta=0\). Only \(k\) and \(\Hg\) remain. For the second
equation the counit gives \(v^q=v\), leaving \(\delta=0\).
This implies \(F=0\) by \eqref{eq:cross}. The power equation
excludes \(\Hp\), and \(\delta=0\) excludes \(\Hg\). Both equations
therefore have the required semantic consequences.

For the lower bounds, let \(H=\Hg\) or \(\Hf\) and let \(f=0\)
be a polynomial identity of \(H\). Fix the counit coordinates
\(z=(z_1,\ldots,z_n)\in k^n\). For a set \(B\) of output positions,
put \(j=|B|\). Before reducing the exponents in the augmentation
coordinates \(t=(t_1,\ldots,t_n)\), collect the terms of
\eqref{eq:normalmono} contributing to \(E_B\) in \(f\). Write
their coefficient as
\[
           f_B^H(z,t)=\sum_{i\ge0} f_{B,i}^H(z,t),
\]
where \(f_{B,i}^H\) is homogeneous of degree \(i\) in \(t\).
For the same expression evaluated in \(\Hp\) we have
\begin{equation*}
                     f_B^{\Hp}(z,t)=f_{B,j}^H(z,t).
\end{equation*}
Indeed, the linear identities used for \(H\) also hold in \(\Hp\).
When \(i>j\) the projected map contains a product \(\mu\), and
when \(i<j\) it contains a coproduct \(\delta\). Both vanish in
\(\Hp\). For \(i=j\) the projected map is unchanged, including
the scalar case \(i=j=0\).

If the degree of \(f\) is less than \(q\), then \(f_B^H(z,t)\)
has degree less than \(q\) in \(t\). For \(H=\Hg\) the same holds
in any degree when the number \(s\) of outputs is less than \(q\),
since \(i\le j\le s\). In either case \(f_B^H(z,t)\) vanishes on
\(k^n\), so the root bound makes it the zero polynomial in \(t\).
Its degree-\(j\) part is therefore zero. Varying \(B\) and \(z\)
shows that \(f=0\) holds in \(\Hp\).

Now \(\Hp\) fails both equations in \eqref{eq:semfinite} at \(v=x\).
This gives the degree bound for \(\Hf\). For \(\Hg\) the same
algebra satisfies the union of all identities of degree below \(q\)
and all identities with fewer than \(q\) outputs. A semantic basis
must contain a member outside this union, proving the two bounds
on a single identity.

\smallskip
\noindent\emph{Infinite fields of characteristic two.}
For \(\Hf\) the formal basis \(\delta v=0\) already attains the
semantic lower bounds. For \(\Hg\) the formal basis \(v_Xv_Y=0\)
has triple \((2,1,2)\). To obtain \((1,2,2)\) use
\begin{equation}\label{eq:semunary}
                     (v\op1)\Delta(v)=v\op v .
\end{equation}
In \(\Hg\), substitution of \(v=tx\) gives \(t^2x\op x\) on
both sides, since \(x^2=0\) and \(\delta x=x\op x\).
We claim that \eqref{eq:semunary} forces \(V^2=0\) over any
field of characteristic two.

Applying \(\id\op\eps_K\) gives \(v^2=0\) for every \(v\in V\).
Thus \(vw=wv\) by polarization in characteristic two. Substituting
\(v+a\) in \eqref{eq:semunary} and removing the diagonal terms gives
\[
 (v\op1)\Delta(a)+(a\op1)\Delta(v)=v\op a+a\op v .
\]
Take \(a=vw\). The first term on the left is
\((v\op v)\Delta(w)\), and the second is
\((w\op1)(v\op1)\Delta(v)=vw\op v\). Cancellation gives
\((v\op v)\Delta(w)=v\op vw\). Expanding \(\Delta(w)\) yields
\[
              vw\op v=-(v\op v)\delta(w)\in vV\op vV ,
\]
since \(\delta(w)\in V\op V\). For \(v\ne0\) we have \(v\notin vV\).
Indeed, \(v=vb\) for \(b\in V\) would give \(v=vb^2=0\).
Projecting the second factor onto the vector space quotient
\(K/vV\) gives \(vw\op\bar v=0\) with \(\bar v\ne0\).
Hence \(vw=0\).

For infinite \(k\), Theorem~\ref{thm:poly} gives all the identities
of \(\Hg\) from \(\mu=0\). This is the only step requiring \(k\)
to be infinite. Over \(\F_q\), \(\Hp\) satisfies \eqref{eq:semunary}
but fails \(G_q=0\), since \(\delta_q(x)=0\) and \(x\tp{q}\ne0\).

For the lower bounds, \(kG\) satisfies all identities of \(\Hg\)
of degree at most one by the one-input argument, and all its scalar
identities since these depend only on counit coordinates.
Yet \(\mu=0\) fails. For generators \(g,h\) of the two factors of
\(G\) we have \((g-1)(h-1)=gh-g-h+1\ne0\) by independence of the
group basis.

It remains to exclude \(n=s=1\). In \(kG\) and \(kC_2\) put
\(z=\eps(X)\). On group basis elements a one-output diagram with
\(d\) inputs multiplies a subset of them, since the groups are
abelian of exponent two. If this subset has size \(j\), evaluation
at \(d\) copies of \(X\) gives \(z^{d-j}X^j\), the unused inputs
contributing counit factors. In both algebras \(X^2=z^2 1\).
Thus a given one-variable expression has the same form
\(a(z)1+b(z)v_X\) in both algebras. If it vanishes on \(kC_2\),
evaluation at \(z1\) and \(z1+x\) gives \(a(z)=b(z)=0\) for every
\(z\in k\). It then vanishes on \(kG\). This excludes \(n=s=1\)
in every degree. Since \(n,s\ge1\) and \(d\ge2\), every attainable
triple dominates \((1,2,2)\) or \((2,1,2)\).
\end{proof}

\section{Comparison with ordinary polynomial identities}\label{sec:ordinary}

Forgetting the coalgebra structure and the antipode leaves just
two algebras, \(D=k[t]/(t^2)\) for \(\Hp,\Hg\), and \(k\times k\)
for \(\Hf,\Hs\). Kruse~\cite{Kruse} and L'vov~\cite{Lvov} proved
that every finite associative ring has a finite basis of identities.
Here we work relative to the unital associative \(k\)-algebra axioms
and determine the least variable count and total degree. This also
covers \(D\) in odd characteristic, where it admits no Hopf structure.

In this section and Appendix~\ref{app:binary} we use ordinary
equational deduction. In either signature, to prove that a set of
equations implies a further equation formally, it suffices to prove
it in every algebra satisfying the given equations. Indeed, take the
term algebra modulo the congruence of provable equalities. This
quotient satisfies the given equations by substitution. Evaluating
the proposed consequence at the classes of the variables proves that
its two sides are congruent.

\begin{proposition}\label{prop:ordinary}
Put \([X,Y]=XY-YX\) and, over \(\F_q\), \(r(X)=X^q-X\).
In each row the indicated identity forms a basis and attains both
minima \((n,d)\).
\[
\begin{array}{@{}llc@{}}
\toprule
\text{Algebra and field} & \text{Identity}&(n,d)\\
\midrule
\text{Either algebra, } |k|=\infty & [X,Y]=0 &(2,2)\\
\F_q\times\F_q & r(X)=0 &(1,q)\\
\F_q[t]/(t^2) & r(X)r(Y)=[X,Y] &(2,2q)\\
\bottomrule
\end{array}
\]
\end{proposition}
\begin{proof}
Both algebras are commutative and contain \(k1\). Over infinite
\(k\), evaluation on scalar tuples forces the commutative image of
any identity to be zero. Hence it follows from \([X,Y]=0\).

Over \(\F_q\) put \(r_i=X_i^q-X_i\) and \(I=(r_1,\ldots,r_n)\)
in \(k[X_1,\ldots,X_n]\).
Division by the monic \(r_i\) leaves a remainder of degree less than
\(q\) in each variable. By the root bound the vanishing ideal of
\(k^n\) is exactly \(I\). This is also the commutative identity ideal
of \(k\times k\), by componentwise evaluation. To derive commutativity
from \(r(X)=0\), observe that \(a^2=0\) gives \(a=a^q=0\). For every
idempotent \(e\) both \(ea(1-e)\) and \((1-e)ae\) have square zero,
so \(e\) is central. The polynomials \(L_c(Z)=1-(Z-c)^{q-1}\)
satisfy
\[
 L_c^2\equiv L_c,\qquad
 Z\equiv\sum_{c\in k}c L_c(Z)\pmod{Z^q-Z}.
\]
Indeed, both congruences hold at every \(Z\in k\). Evaluating at
an arbitrary element of an algebra satisfying \(r(X)=0\) expresses
that element as a linear combination of central idempotents.

For \(D\), a commutative polynomial \(f\) satisfies
\[
 f(u+t v)=f(u)+t\sum_{i=1}^n v_i\,\partial_i f(u)
 \qquad(u,v\in k^n).
\]
Taking \(v=0\) and then the standard basis vectors shows that
\(f\) is an identity of \(D\) precisely when \(f\) and all its first
partial derivatives vanish on \(k^n\). For such an \(f\), write
\(f=\sum_i g_i r_i\). Since \(q=0\) in \(k\),
\(\partial_i f(u)=-g_i(u)\). This proves that the commutative
identity ideal of \(D\) is \(I^2\), the reverse inclusion following
from the product rule. The generators \(r_i r_j\), including
\(i=j\), are substitutions in \(r(X)r(Y)=0\).

Conversely, assume \(r(X)r(Y)=[X,Y]\). Setting \(Y=X\) gives
\(r(X)^2=0\), so \(r(r(X))=-r(X)\). Adding the equations at
\((r(X),Y)\) and \((X,Y)\) yields \([X^q,Y]=0\). Thus \(X^q,Y^q\)
are central. For \(U=r(X)\), \(V=r(Y)\) we get
\[
       UV=[X,Y]=[U,V]=UV-VU .
\]
Hence \(VU=0\). Interchanging \(X,Y\) gives \(UV=0\) and therefore
\([X,Y]=0\).

Let \(T\) be the algebra of upper triangular \(2\times2\) matrices
over \(k\). For infinite \(k\) it satisfies every one-variable
identity of either algebra and every identity of degree at most
one. Over \(\F_q\) it satisfies all one-variable identities of \(D\),
since \(r(X)\) is strictly upper triangular and the univariate
identity ideal is \((r(X)^2)\). As \(T\) is noncommutative, this
proves the two-variable bounds. Constants cannot suffice for
\(\F_q\times\F_q\).

In each finite case some basis identity must have nonzero
commutative image, or \(k[Z]\) would satisfy the basis.
The least degree in \(I\) is \(q\). For \(f\in I^2\) of degree
below \(2q\), division by the \(r_i\) gives
\(f=\sum_i g_i r_i\) with \(\deg g_i<q\), as every step lowers
the degree of the term being reduced and the remainder vanishes.
The derivative calculation above gives \(g_i\in I\), hence
\(g_i=0\) for every \(i\). Thus \(I^2\) has least degree \(2q\).
\end{proof}

Over a finite field of characteristic two, the ordinary identities
of \(D\) thus have least basis degree \(2q\). With the Hopf operations
the least formal basis degree is \(q+1\) for \(\Hp\) and \(q\)
for \(\Hg\).

\section{Further questions}\label{sec:questions}

Corollary~\ref{cor:unbounded} keeps the dimension fixed and varies
the ground field. To ask what happens when the field is fixed, let
\(s_{\mathrm f}(H)\) and \(s_{\mathrm{sem}}(H)\) denote the least
output arities of formal and semantic polynomial bases, respectively.
In each minimum we allow arbitrary sets of identities and impose no
bound on the number of variables or the degree.

\begin{question}\label{q:fixed}
Is there a sequence of finite-dimensional Hopf algebras \(H_i\)
over \(\F_2\), each admitting a finite formal basis, for which
\[
            s_{\mathrm f}(H_i)-s_{\mathrm{sem}}(H_i)
                      \longrightarrow\infty ?
\]
Can this happen with \(s_{\mathrm{sem}}(H_i)\le 2\) for every \(i\)?
\end{question}

The two coproducts in the introduction extend to the same family
of truncated polynomial algebras
\[
       A_e=k[x]/(x^{2^e}),\qquad k=\F_q,\quad q=2^a,\quad a,e\ge1 .
\]
Indeed, the Frobenius identity shows that \(x^{2^e}=0\) is
preserved both when \(x\) is primitive and when \(1+x\) is
group-like. Already for \(e=2\), if \(x\) is primitive then so
is \(x^2\), and the two are linearly independent. For either
coproduct, multiplication sends \(x\op x\) to \(x^2\ne0\). A
linear operation can therefore reduce the number of projected
factors, a possibility excluded in the proof of
Theorem~\ref{thm:criterion}.

\begin{question}\label{q:truncation}
For \(e\ge2\), does each of these two Hopf structures on \(A_e\)
admit a finite formal basis of polynomial identities? For the first
case \(A_2=k[x]/(x^4)\), what are the least possible variable count,
output arity and total degree for each coproduct? Can a single
identity attain the three minima simultaneously?
\end{question}

For a different extension of \(\Hg\), let \(E_m=(C_2)^m\) and
\(H_m=kE_m\) over the same finite field of characteristic two.
Write \(\Lambda_m\) for the linear identities of \(H_m\) together
with \(\eps(X)^q=\eps(X)\). For \(m=1\),
Corollary~\ref{cor:criticalquotient} describes the largest proper
family containing these laws and closed under formal deduction.
If \(g,h\) generate \(E_2\), then
\((g-1)(h-1)=gh-g-h+1\ne0\). Hence multiplication can again
reduce the number of projected factors.

\begin{question}\label{q:elementary}
For \(m\ge2\), is there a largest proper family \(\mathcal N_m\)
of polynomial identities of \(H_m\) containing \(\Lambda_m\) and
closed under formal deduction? If it exists, is there an integer
\(b=b(m,q)\), independent of the number of variables and outputs,
such that for every identity \(f=0\) with \(s\) outputs,
\[
 (f=0)\in\mathcal N_m
 \quad\Longleftrightarrow\quad
 (\pi_B f=0)\in\mathcal N_m\ \text{for every } B\subseteq\sset{s}
                           \text{ with } |B|\le b \,?
\]
Here \(\pi_B\) applies \(P\) on \(B\) and the counit elsewhere.
\end{question}

\appendix
\section{The binary reducts over the field of two elements}\label{app:binary}

We retain only addition and multiplication, with no constants or
scalar operations. The background identities are associativity of
both operations, commutativity of addition and both distributive laws.

\begin{corollary}\label{cor:binary}
In the signature \((+,\cdot)\) each of the following algebras has
the indicated one-identity basis.
\[
\begin{array}{@{}ll@{}}
 \F_2\times\F_2 & 2X+Y^2=Y,\\
 \F_2[t]/(t^2) & Y+2X+YX+X^2Y^2+X^2Y+XY^2=Y .
\end{array}
\]
Here \(2X=X+X\). The degree is the maximum word length on either
side after expansion by distributivity. Both algebras require two
variables. The least degrees are \(2\) and \(4\), respectively.
\end{corollary}
\begin{proof}
For either identity, substituting \(X=a,Y=b\) writes \(b=a+c\)
for some \(c\). Thus every additive translation is onto. Fix \(a\)
and choose \(e\) with \(a+e=a\). Writing \(b=a+c\) gives
\(b+e=(a+e)+c=b\) for every \(b\). Surjectivity of translation by
\(b\) gives \(d\) with \(b+d=e\). Hence addition is an abelian group.
Now \(ae=a(e+e)=ae+ae\) gives \(ae=e\) by cancellation, and
similarly \(ea=e\). Substituting \(Y=e\) yields \(2X=e\).

The first identity reduces to \(Y^2=Y\), which implies commutativity
by expanding \((X+Y)^2\). The second reduces to
\(r(X)r(Y)=[X,Y]\) with \(q=2\). The derivation of commutativity
and \(r(X)r(Y)=0\) in Proposition~\ref{prop:ordinary} uses no unit.
For either ideal argument, expand the coefficients of the generators
into monomials. A positive-degree monomial acts by multiplication,
the coefficient \(1\) leaves the generator unchanged and \(2X\)
represents zero. This realizes the ideal expressions in the binary
signature.

For an identity \(f=g\) of degree below \(2\) or \(4\), respectively,
the commutative image of \(f+g\) vanishes by the proof of
Proposition~\ref{prop:ordinary}. Hence \(\F_2[Z]\) satisfies all
such identities. The displayed equations fail there at \((0,Z)\)
and \((Z,Z)\), respectively.

On a two-element semilattice, taking both operations to be meet
gives the background laws and every one-variable identity without
constants. It violates \(2X+Y=Y\), an identity of both algebras.
\end{proof}

\section*{Declaration of generative AI and AI-assisted technologies in the manuscript preparation process}

The authors used OpenAI Codex to explore examples, develop and check
proofs, locate references, and draft and revise the manuscript.
The proofs do not rely on computational verification. Both authors
take full responsibility for the content of this article.

\end{document}